\documentclass[11pt,reqno]{amsart}

\usepackage[utf8]{inputenc}
\usepackage{amsmath,amssymb,amsthm,mathrsfs}
\usepackage[margin=1.1in]{geometry}
\usepackage{hyperref}
\usepackage{xcolor}
\theoremstyle{plain}
\newtheorem{theorem}{Theorem}[section]

\newtheorem{lemma}[theorem]{Lemma}
\newtheorem{corollary}[theorem]{Corollary}

\theoremstyle{definition}
\newtheorem{remark}[theorem]{Remark}
\newtheorem{definition}[theorem]{Definition}

\DeclareMathOperator{\osc}{osc}

\newcommand{\HH}{\mathcal H}
\newcommand{\CC}{\mathcal C}

\newcommand{\bS}{\mathbb S}
\newcommand{\Ham}{\mathcal H}

\newcommand\raisepunct[1]{\,\mathpunct{\raisebox{0.5ex}{#1}}}
\title[Calabi-Choe Problem in $\mathbb{S}^3$]
{On the Calabi-Choe Problem for minimal surfaces of $\mathbb{S}^3$}

\author[G. Pacelli Bessa]{G. Pacelli Bessa}
\address{Department of Mathematics, Universidade Federal do Cear\'{a}-UFC, 60.440-900, Fortaleza, Brazil}
\email{bessa@mat.ufc.br}
\author{Leandro F. Pessoa}
\address{Universidade Federal do Piau\'i \\ Departamento de Matematica \\ 64049-550, Teresina, Brazil}
\email{leandropessoa@ufpi.edu.br}

\subjclass[2020]{Primary 53A10, 53C42; Secondary 58J65, 31C12}
\keywords{Minimal surfaces, stochastic completeness, mean exit time, limit set.}
\begin{document}

\begin{abstract}
In this note, we investigate the geometry of the limit set of a stochastically complete minimal surface immersed in a hemisphere of $\mathbb{S}^3$. We show that if the equatorial part of the limit set of the surface has $2$-dimensional Hausdorff measure strictly smaller than $4\pi$, then the surface has finite mean exit time and, consequently, $M$ is stochastically incomplete. 
\end{abstract}

\maketitle

\section{Introduction}
Calabi's problem about the existence of complete minimal surfaces in $\mathbb{R}^{3}$ subject to extrinsic constraints has played a central role in the development of modern minimal surface theory (see \cite{Calabi, Chern, Yau1, Yau2}). The construction of complete non-planar minimal surfaces between two parallel planes by L. Jorge and F. Xavier \cite{Jorge-Xavier}, followed by Nadirashvili's construction of complete bounded minimal surfaces \cite{Nadirashvili}, led to new questions  and techniques that greatly enriched the theory \cite{AF15, CM08,FMM12,MM05,MPR21}, see also \cite[Chapter~7]{AFLbook21} for a comprehensive account. 

These constructions naturally led to the study of intrinsic and
extrinsic geometric conditions that prevent such immersions.
A pioneering result in this direction is due to H.~Omori
\cite{Omori}, who proved that no complete Riemannian manifold with sectional curvature bounded below admits a minimal immersion into  non-degenerate Euclidean cones. This motivated the study of half-space theorems in different ambient
spaces for several classes of minimal surfaces, including surfaces
with bounded curvature, properly immersed surfaces, embedded surfaces
of finite topology, and parabolic surfaces
(see \cite{BJO,BJP24,CM08,HM90,RSS13,Xavier84} and the references therein).

Inspired by Calabi's problem, J. Choe  \cite{Choe} asked whether there exists a complete immersed minimal surface in $\mathbb S^3$ disjoint from a great $2$-sphere, or equivalently, whether it can be immersed into an open hemisphere. We refer to this question as Calabi-Choe's problem. It is worth noting that, by Frankel’s property \cite{Frankel} or by the two-piece property \cite{Ros}, every compact minimal surface immersed in $\mathbb{S}^3$ must intersect any great $2$-sphere. The compactness of the ambient space thus restricts this problem to the class of non-compact, non-properly immersed minimal surfaces. 

Other natural classes of minimal surfaces are also excluded from this setting. For instance, parabolic minimal surfaces cannot be immersed in an open hemisphere since the restriction of the coordinate functions of $\mathbb{S}^3$ to a minimal surface are eigenfunctions for the signed Laplacian with eigenvalue $2$. Much less evident is the fact  that complete embedded minimal surfaces of finite topology are also excluded, since they must be compact by \cite[Cor.1.2]{MP_Finite_topology}.

We may also exclude complete minimal surfaces immersed with bounded curvature. Indeed, if $\varphi \colon M^2 \rightarrow \mathbb{S}^3$ is a minimal surface with bounded curvature contained in an open hemisphere $B_{\pi/2}(o)\subset \mathbb S^3$, for some $o\in\mathbb S^3$, then its limit set $\Lambda_\varphi$, which is defined as
\begin{equation}\label{eq:limit}
\Lambda_\varphi=
\bigcap_{K\Subset M}\overline{\varphi(M\setminus K)},
\end{equation}
must intersect the equator $S_o = \partial B_{\pi/2}(o)$. This fact is a simple application of the weak maximum principle at infinity \cite{AMR_book,PRS}: for every $u\in C^2(M)$ with $u^*=\sup_Mu<\infty$, there are points $x_j$ such that
\[
u(x_j)>u^*-j^{-1}\quad \text{and} \quad \Delta u(x_j)<j^{-1}.
\]
Once the equatorial limit set $\lambda_\varphi=\Lambda_\varphi\cap S_o$ is non-empty, we can adapt the argument from the proof of \cite[Thm.1.5]{BJO} (see also \cite[Thm.2.2]{BCP}) to deduce that $\lambda_\varphi \equiv S_o$ is a stable minimal limit leaf of $\Lambda_\varphi$. This contradicts the fact that there are no stable minimal surfaces in $\mathbb{S}^3$.


Motivated by this phenomenon, we investigate whether the equatorial
limit set alone can impose restrictions on the existence of minimal
surfaces immersed in an open hemisphere of $\mathbb{S}^3$. We consider this question for
the class of minimal surfaces with infinite mean exit time, a condition
that has also been used to obtain non-immersibility results in other
geometric settings (see \cite{BMP,BM}).
\begin{theorem}\label{thm:main}
Let $\varphi \colon M^2\to\bS^3$ be a minimal surface immersed in an open hemisphere $B_{\pi/2}(o)$ for some $o \in \mathbb{S}^3$. If
\begin{equation}\label{eq:main-hypothesis}
\Ham^2(\lambda_\varphi)<4\pi=\Ham^2(S_o),
\end{equation}
then $M$ has finite mean exit time $E_{M}<\infty$. 
\end{theorem}

We emphasize that geodesic completeness is not assumed in our results. Here $\HH^2$ is the $2$-dimensional Hausdorff measure normalized to agree with the Riemannian $2$-volume on a smooth surface. Since $\lambda_{\varphi}$ is closed, the hypothesis $\HH^2(\lambda_{\varphi})<4\pi$ is equivalent to  $\lambda_{\varphi}\ne S_o$. 

The mean exit time of Brownian motion $X_t$ from a domain $D \subset M$ is defined as the expected value $E_D(x) \doteq  \mathbb{E}[\tau_{_D}^{x}]$ 
 of the variable $\tau_{_D}^{x}=\inf\{t \geq 0 \colon X_t \notin D, X_0=x\}$
with respect to the probability measure $\mathbb{P}_x$ weighting those Brownian paths starting at $X_0 = x \in D$. The class of manifolds with infinite mean exit time includes the class of stochastically complete manifolds (see \cite{BPS,Grigoryan,PPS} for more details). A beautiful result due to S. Pigola, M. Rigoli, and A.G. Setti \cite{PRS_proc} showed that stochastic completeness is equivalent to the validity of the weak maximum principle at infinity. In particular, every properly immersed  minimal submanifold, or every manifold whose Ricci curvature decays at most 
quadratically $\text{Ric}(x) \geq -c^2\rho^2(x)$, where $\rho(x) = \text{dist}(o,x)$ is the intrinsic distance function, is stochastically complete (cf. \cite{AMR_book,PRS}). The following result is a direct consequence of Theorem~\ref{thm:main}.

\begin{corollary}
Let $\varphi \colon M^2\to\bS^3$ be a stochastically complete minimal surface immersed in an open hemisphere $B_{\pi/2}(o)$ for some $o \in \mathbb{S}^3$. Then $\lambda_\varphi \equiv S_o$.
\end{corollary} 

The proof of Theorem~\ref{thm:main} follows the elliptic point of view introduced in \cite{BMP} to investigate non-immersibility problems, which is based on the mean exit time comparison argument developed by \cite{Markvorsen} (see also \cite{BM}). We combine this approach with the construction of barriers adapted to a suitable finite covering of the equatorial limit set of the immersion, which are locally subharmonic and have a globally controlled Laplacian, (cf. \cite{BJM, BJM1}).

This note is organized as follows: in Section~\ref{sec:barriers}, we build the barriers that will be used in the proof of Theorem~\ref{thm:main}. In Section~\ref{sec:proof}, we provide the main covering lemma and present the proof of Theorem~\ref{thm:main}. Finally, in  Appendix~\ref{sec:content}, we include, for the interested reader, an LLM-assisted generalization of the arguments developed by the authors, extending the results to minimal submanifolds $M^m$ immersed into $S^n$, with 
$2\le m<n$.

\section{Construction of the barriers}\label{sec:barriers}

Let $\varphi \colon M^2 \rightarrow \mathbb{S}^3$ be a minimal surface isometrically immersed in an open hemisphere $\mathbb{S}^3_+$ determined by the north pole $o \in \mathbb{S}^3$. We will denote by $S_o$ the totally geodesic equatorial surface that is the boundary of $\mathbb{S}^3_+$. Throughout this section, we will build the barriers necessary for the proof of our main result. These barriers are inspired by those constructed in \cite{BJM,BJM1}.

Let $\xi \colon [0,\pi] \rightarrow \mathbb{R}$ be a continuous, non-increasing function.
Let $\psi \in C^2((0,\pi))$ be the solution of the following problem
\begin{equation}\label{eq_psi}
\left\lbrace 
\begin{array}{ll}
(\psi'(t) \sin (t))' = \xi(t) \sin (t)     & \text{in } \ (0,\pi), \\[0.2cm]
\lim_{t\rightarrow 0^+} \psi'(t)\sin (t) = 0.     & 
\end{array}
\right.
\end{equation}
The first equality in \eqref{eq_psi} means that the function $\psi$ satisfies 
$$\psi''(t) + \cot (t) \psi'(t) = \xi(t). $$
Moreover, integrating \eqref{eq_psi} over $[\epsilon,t]$ and using the limit condition as $\epsilon \rightarrow 0^+$, we obtain
\begin{equation}
 \psi'(t) = \frac{1}{\sin (t)} \int_0^t \xi(s) \sin (s) \, ds .   
\end{equation}
If we consider $\psi(0) = 0$, by the continuity of $\xi$, we may write
$$\psi(t) = \int_0^t \frac{1}{\sin \tau} \int_0^\tau \xi(s) \sin (s) \, ds d\tau.$$

Let us first construct a radial barrier on the open hemisphere $\mathbb{S}^3_+$ depending on the distance function from the north pole $\rho_o(x) = \text{dist}_{\mathbb{S}^3}(o,x)$, for all $x \in \mathbb{S}^3_+$. In this case, we simply take the restriction of problem \eqref{eq_psi} to $(0,\frac{\pi}{2})$ and consider the constant function $\xi \equiv 1$ to obtain a barrier $\psi_o$ given by
$$\psi_o(t) = \int_0^t \frac{1-\cos \tau}{\sin \tau} d\tau = - 2 \ln \cos \left(\frac{t}{2}\right) \quad \text{for } \ t \in (0,\frac{\pi}{2}).$$

\begin{lemma}\label{barrier_1}
Let $\varphi \colon M^2 \rightarrow \mathbb{S}^3_+$ be a minimal surface, and let $w_o \colon M \rightarrow \mathbb{R}$ be a function given by $w_o \doteq \psi_o(\rho_o)$. Then, $w_o \in C^2(M)$ and
\begin{itemize}
    \item [i)] $\displaystyle \Delta_M w_o \geq \frac{2\cos (\rho_o)}{1+\cos (\rho_o)} \geq 0$  in $M$;
    \item[]
    \item[ii)] $\osc_M w_o = \ln 2$.
\end{itemize}
\end{lemma}
\begin{proof}
Given $x \in \varphi^{-1}(\mathbb{S}^2_+\backslash \{o\})$, we know that the hessian of $\psi_o$ is given by
\begin{equation*}
\nabla^2 \psi_o(\rho_o) = \psi_o''d\rho_o\otimes d\rho_o + \psi_o' \cot (\rho_o) \left(\langle \cdot,\cdot \rangle_{\mathbb{S}^3} - d\rho_o \otimes d\rho_o\right),
\end{equation*}
and its eigenvalues are  $\psi_o''$ with multiplicity one, and $\psi_o' \cot (\rho_o) $ with multiplicity two. We analyze two cases: first, if $\psi_o''> \psi_o' \cot (\rho_o)$, then by the min-max principle (see \cite[Lem. 2.3]{JT})
\begin{eqnarray*}
\Delta_M w_o &= & \sum_{i=1}^{2} \nabla^2 \psi_o(\rho_o)(e_i,e_i)\\[0.2cm]
&\geq & 2\psi_o' \cot (\rho_o) \\[0.2cm]
&=& \frac{2\cos (\rho_o)}{1+\cos (\rho_o)}.
\end{eqnarray*}
If $\psi_o''\leq \psi_o'\cot (\rho_o)$, then 
\begin{eqnarray*}
\Delta_M w_o &= & \sum_{i=1}^{2} \nabla^2 \psi_o(\rho_o)(e_i,e_i)\\[0.2cm]
&\geq & \psi_o'' + \psi_o' \cot (\rho_o) \\[0.2cm]
&=& 1 \\[0.2cm] & \geq& \frac{2\cos (\rho_o)}{1+\cos (\rho_o)}.
\end{eqnarray*}
To finish the proof of item $i)$, we observe that smoothness at the points $q \in \varphi^{-1}(o)$ follows from the Taylor expansion of $\psi_o$ near $0$. Item $ii)$ follows easily from the monotonicity of $\psi_o$ and the fact that $\psi_o(\pi/2) = \ln 2$.
\end{proof}

We now turn our attention to the construction of  barriers centered at points of the equator $S_o$. For a fixed origin $o_i \in S_o$, we consider the distance function $\rho_i(x) \doteq \text{dist}_{\mathbb{S}^3}(o_i,x)$ for $x \in \mathbb{S}^3$. For fixed radii
\[
0<r_i<R_i\le\frac\pi2
\]
we take a continuous and non-increasing function  $\zeta_i \colon [0,\pi]\to [0,1]$ satisfying
\begin{equation}\label{eq:cutoff-conditions}
\zeta_i \equiv1\ \text{ on }[0,r_i],
\qquad
\zeta_i \equiv0\ \text{ on }[R_i,\pi].
\end{equation}
For $\xi_i = \zeta_i - \gamma_i$, with $\gamma_i \in (0,1)$ to be chosen, we may consider $\psi_i$ as the solution to problem \eqref{eq_psi}. In this case, the limit condition in \eqref{eq_psi} at $t=0$ gives
\begin{equation}\label{eq_psi'}
\psi'_i(t) \sin (t) = \int_0^t \zeta_i(s)\sin (s) \,ds - \gamma_i(1-\cos (t)).
\end{equation}
Again, if we put $\psi_i(0) = 0$ we may have
$$\psi_i(t) = \int_0^t \frac{1}{\sin \tau} \int_0^\tau \zeta_i(s) \sin (s) \, ds d\tau - \gamma_i(t-\sin (t)).$$
In order to guaranty the monotonicity of $\psi_i$ on $[0,\pi]$, let us ask that 
\begin{equation}\label{lim_cond_pi}
\lim_{t\to \pi^-} \psi_i'(t) \sin (t) = 0.
\end{equation}
Indeed, with this choice, the function $\psi_i'(t)\sin (t)$ vanishes at $t=0,\pi$, and since $\zeta_i$ is continuous and satisfies $\zeta_i(r_i)=1$ and $\zeta_i(R_i)=0$, there exists $c_i \in (r_i,R_i)$ such that $\zeta_i(t) \geq \gamma_i$ for $t \in [0,c_i]$ and $\zeta_i(t) \leq \gamma_i$ for $t \in [c_i,\pi]$. Thus,
$$(\psi_i'(t)\sin (t))' =  (\zeta_i(t) - \gamma_i)\sin (t) \geq 0 \quad \text{in } \ [0,c_i]$$
and
$$(\psi_i'(t)\sin (t))' =  (\zeta_i(t) - \gamma_i)\sin (t) \leq 0 \quad \text{in } \ [c_i,\pi].$$ Thus $\psi_i'(t)\sin (t)\geq 0$ and it follows that $\psi_i' \geq 0$ for every $t\in (0,\pi)$.

If one were to have the behavior in \eqref{lim_cond_pi}, one would then define  
$$\gamma_i \doteq \frac{1}{2}\int_0^\pi \zeta_i(s) \sin (s)\, ds.$$
Since $\chi_{_{[0,r_i]}}\le\zeta_i\le\chi_{_{[0,R_i]}}$, we have
\begin{equation}\label{ineq_gamma_i}
0< \frac{1-\cos r_i}{2} \leq \gamma_i \leq \frac{1- \cos R_i}{2}< 1.
\end{equation}


\begin{lemma}\label{barrier_2}
Let $\varphi \colon M^2 \rightarrow \mathbb{S}^3_+$ be a minimal surface, and let $o_i \in S_o = \partial \mathbb{S}^3_+$. Let $w_i \colon M \rightarrow \mathbb{R}$ be a function given by $w_i \doteq \psi_i(\rho_i)$. Then, $w_i \in C^2(M)$ and
\begin{itemize}
    \item [i)] $\displaystyle \Delta_M w_i \geq (1-\gamma_i)\frac{2\cos \rho_i}{1+\cos \rho_i} \geq \frac{(1+\cos R_i)\cos r_i}{1+\cos r_i} > 0$ in $\varphi^{-1}\left(B_{r_i}(o_i)\right)$;
    \item[]
    \item[ii)]  $\displaystyle \Delta_M w_i \geq -\gamma_i$ in $M$;
    \item[]
    \item[iii)] $\osc_M w_i = \psi_i(\pi) < \infty$.
\end{itemize}
\end{lemma}
\begin{proof}
To show the validity of item $i)$, we first note that $\zeta_i \equiv 1$ on $[0,r_i]$, and thus, it follows from \eqref{eq_psi'} that
\begin{equation}
\psi_i'(t) = (1-\gamma_i)\tan \left(\frac{t}{2}\right) \quad \text{on } \ (0,r_i).
\end{equation}
Since the eigenvalues of $\nabla^2 w_i$ are 
$$\psi''_i(\rho_i) = \frac{1-\gamma_i}{1+\cos \rho_i}  \quad \text{for } \ \rho_i \in (0,r_i),$$ with multiplicity one, and 
$$\psi_i'(\rho_i) \cot \rho_i = (1-\gamma_i)\frac{\cos \rho_i}{1 + \cos \rho_i} \quad \text{for } \ \rho_i \in  (0,r_i), $$
with multiplicity two, comparing both quantities we can see that 
\begin{eqnarray*}
\Delta_M w_i &= & \sum_{j=1}^{2} \nabla^2 \psi_i(\rho_i)(e_j,e_j)\\[0.2cm]
&\geq & 2\psi_i' \cot \rho_i \\[0.2cm]
&=& (1-\gamma_i)\frac{2\cos \rho_i}{1+\cos \rho_i} \quad \text{for } \ \rho_i \in (0,r_i).
\end{eqnarray*}
The second inequality in item $i)$ follows directly from \eqref{ineq_gamma_i}.
Regarding item $ii)$, following the same computations from Lemma~\ref{barrier_1}, whenever $\rho_i \in  (0,\frac{\pi}{2}]$ we can compute
\begin{eqnarray*}
\Delta_M w_i &= & \sum_{j=1}^{2} \nabla^2 \psi_i(\rho_i)(e_j,e_j)\\[0.2cm]
&\geq & \frac{2\cos \rho_i}{1+\cos \rho_i}(\zeta_i(\rho_i) - \gamma_i)\\[0.2cm]
&\geq & -\gamma_i .
\end{eqnarray*}
When $\rho_i \in (\frac{\pi}{2},\pi)$, we have $\zeta_i \equiv 0$ and it follows from \eqref{eq_psi'} that
\begin{equation}
\psi_i'(\rho_i) = \gamma_i \frac{1+\cos \rho_i}{\sin \rho_i}, 
\end{equation}
which gives
\begin{equation}
\psi_i'(\rho_i) \cot \rho_i = \gamma_i \frac{\cos \rho_i}{1-\cos \rho_i} \geq -\frac{\gamma_i}{2}
\end{equation}
and 
\begin{equation}
\psi_i''(\rho_i) = -\frac{\gamma_i}{1-\cos \rho_i} \leq -\frac{\gamma_i}{2}.
\end{equation}
Therefore, 
\begin{eqnarray*}
\Delta_M w_i &\geq & \psi_i''(\rho_i) + \psi_i'(\rho_i) \cot \rho_i\\[0.2cm]
&\geq & -\gamma_i \quad \text{ for} \ \rho_i \in (\frac{\pi}{2},\pi).
\end{eqnarray*}
Finally, to prove item $iii)$, we integrate \eqref{eq_psi'} to obtain
$$\psi_i(r_i) = -2(1-\gamma_i)\ln \cos\left(\frac{r_i}{2}\right),$$
$$\psi_i(\pi)-\psi_i(R_i) = -2\gamma_i \ln \sin\left(\frac{R_i}{2}\right).$$
and 
$$\psi_i(R_i) - \psi_i(r_i) \leq \int_{r_i}^{R_i} \frac{2\gamma_i}{\sin (t)}dt \leq \frac{2(R_i -r_i)}{\sin r_i}.$$
Summing up, we conclude that
$$\osc_M w_i = \psi_i(\pi) \leq -2(1-\gamma_i)\ln \cos\left(\frac{r_i}{2}\right) -2\gamma_i \ln \sin\left(\frac{R_i}{2}\right) + \frac{2(R_i -r_i)}{\sin r_i} < \infty.$$
\end{proof}

\section{Proof of Theorem~\ref{thm:main}}\label{sec:proof}

We start by recalling that $\mathcal{H}^2(S_o) = 4\pi$ and, since $S_o$ is a totally geodesic surface in $\mathbb{S}^3$, the area of a disk $D_\rho \subset S_o$ of radius $0<\rho<\pi$ is given by $\mathcal{H}^2(D_\rho) = 2\pi (1-\cos \rho)$. This leads to the following identities
\begin{equation}\label{def_Theta}
\Theta(\rho) \doteq \frac{1-\cos \rho}{2} = \frac{\mathcal{H}^2(D_\rho)}{4\pi} = \frac{\mathcal{H}^2(D_\rho)}{\mathcal{H}^2(S_o)}.
\end{equation}
The function $\Theta$ introduced above is connected to the normalization constant $\gamma_i$ via \eqref{ineq_gamma_i}, which can be rewritten as
\begin{equation}\label{ineq_gamma_i_2}
\Theta(r_i) \leq \gamma_i \leq \Theta(R_i).
\end{equation}
By assumption, we can find $0< \sigma<1$ such that, the set $\lambda_{\varphi} = \lim \varphi \cap S_o$, satisfies
$$\sigma = \frac{\mathcal{H}^2(\lambda_{\varphi})+\eta}{\mathcal{H}^2(S_o)} < 1,$$
for some small $\eta > 0$. Given $0< \epsilon < \pi/10$, we define
\begin{equation}\label{def_theta_eps}
    \theta_\epsilon \doteq \frac{(1+\cos(2\epsilon))\cos\epsilon}{2} .
\end{equation}
We note that $\theta_\epsilon \to 1$ as $\epsilon \to 0$. We then fix $\epsilon$ such that
$$\sigma < \theta_\epsilon < 1.$$

A key point in the proof is the existence of a sharp covering for the equatorial limit set $\lambda_{\varphi}$ by small balls centered at points of the equator $S_o$. 

\begin{lemma}[Sharp covering]\label{lem:covering}
Let $S\subset\bS^3$ be a totally geodesic $2$-sphere and $E\subset S$
compact. For every $\eta>0$ and every
$\epsilon\in(0,\pi/10)$, there are finitely many $o_1,\dots,o_N\in S$
and radii $r_1,\dots,r_N\in(0,\epsilon]$ with
\[
E\subset\bigcup_{i=1}^NB_{r_i}(o_i) \subset \mathbb{S}^3
\qquad\text{and}\qquad
\sum_{i=1}^N\Theta(r_i) < \frac{\mathcal{H}^2(E)+\eta}{4\pi}.
\]
\end{lemma}
\begin{proof}
For $q \in S$ and $\rho \in (0,\pi)$ we set $D_\rho(q) = B_\rho(q)\cap S$. By \eqref{def_Theta} we have $\mathcal{H}^2(D_\rho(q))=4\pi\Theta(\rho)$ and a simple computation gives
\begin{equation}\label{sup_5r}
\sup_{0<\rho\le\pi/10}\frac{\mathcal{H}^2(D_{5\rho}(q))}{\mathcal{H}^2(D_\rho(q))}
=\sup_{0<\rho\le\pi/10}\frac{\sin^2(5\rho/2)}{\sin^2(\rho/2)}=25 .
\end{equation}
Let us fix $\eta>0$, $\epsilon\in(0,\pi/10)$, and choose an open subset $U\subset S$ such that $E\subset U$ and $\mathcal{H}^2(U)<\mathcal{H}^2(S)+\eta/4$. The family $\mathcal F=\{\overline{D_\rho(q)}:q\in E,\ 0<\rho\le\epsilon/2,\
\overline{D_\rho(q)}\subset U\}$ is a fine cover of $E$, so by the
Vitali Covering Theorem \cite[Thm.1.6]{Heinonen}, there is a countable, pairwise disjoint
subfamily $\{\overline{D_{t_j}(q_j)}\}_{j\in\mathbb{N}}\subset\mathcal F$ with
$\mathcal{H}^2(E\setminus\bigcup_j\overline{D_{t_j}(q_j)})=0$.
Since $D_{t_j}\subset U$ are pairwise disjoint, we have
\begin{equation}\label{eq:vitali-sum}
\sum_{j\in\mathbb{N}}\mathcal{H}^2(D_{t_j}(q_j))\le \mathcal{H}^2(U)<\mathcal{H}^2(E)+\frac\eta4 .
\end{equation}
Choose $J$ with $\sum_{j>J}\mathcal{H}^2(D_{t_j}(q_j))<\delta_0$, for some small $\delta_0>0$ to be chosen.
We now let $K \doteq E\setminus\bigcup_{j\le J}D_{t_j}(q_j)$ be a compact set that satisfies
\[
K\subset\Bigl(E\setminus\bigcup_{j\in\mathbb{N}}\overline{D_{t_j}(q_j)}\Bigr)
\cup\bigcup_{j>J}\overline{D_{t_j}(q_j)}
\cup\bigcup_{j\le J}\partial D_{t_j}(q_j),
\]
so that $\mathcal{H}^2(K)<\delta_0$. We pick an open set $V\supset K$ with $\mathcal{H}^2(V)<\delta_0$. For
each $y\in K$ pick $s_y\in(0,\epsilon/5]$ such that
$\overline{D_{s_y}(y)}\subset V$. Finitely many $D_{s_y}(y)$ cover $K$,
and the $5r$-Covering Lemma \cite[Thm.1.2]{Heinonen} extracts pairwise disjoint
$D_{s_1}(y_1),\dots,D_{s_L}(y_L)$ among them with
\[
K\subset\bigcup_{\ell=1}^LD_{5s_\ell}(y_\ell),
\quad \text{and} \quad
\sum_{\ell=1}^L \mathcal{H}^2(D_{5s_\ell}(y_\ell))
\le 25 \sum_{\ell=1}^L \mathcal{H}^2(D_{s_\ell}(y_\ell))\le 25 \mathcal{H}^2(V)< 25\delta_0 .
\]
We may set $\delta_0 \doteq \eta/100$ to obtain 
\[\sum_{\ell=1}^L \mathcal{H}^2(D_{5s_\ell}(y_\ell))
\le \frac{\eta}{4}.
\]

Now, we relabel the finite family of open disks
$\{D_{t_j}(q_j)\}_{j\le J}\cup\{D_{5s_\ell}(y_\ell)\}_{\ell\le L}$ as $\{D_{r_i}(o_i)\}_{i=1}^N$ to obtain a finite cover of $E$ by open disks with radii $r_i < \epsilon$, and with
total area 
$$\mathcal{H}^2\left(\bigcup_{i=1}^N D_{r_i}(o_i)\}\right) < \mathcal{H}^2(E)+\eta/4+\eta/4<\mathcal{H}^2(E)+\eta.$$
Thus, the result follows by noting that $D_{r_i}(o_i)\subset B_{o_i}(r_i)$ and from \eqref{def_Theta}.
\end{proof}

Continuing the proof, we apply Lemma \ref{lem:covering} to the fixed data $\eta > 0$ and $\epsilon \in (0,\pi/10)$ to obtain a finite covering of $\lambda_{\varphi}$ such that
$$
\lambda_{\varphi} \subset\bigcup_{i=1}^NB_{r_i}(o_i) \subset \mathbb{S}^3
\qquad\text{and}\qquad
\sum_{i=1}^N\Theta(r_i) < \frac{\mathcal{H}^2(\lambda_{\varphi})+\eta}{\mathcal{H}^2(S)} = \sigma,
$$
with $r_i < \epsilon$ for all $i=1, \ldots, N$.
Since $\Theta$ is a continuous function, we can take $R_i> r_i$ but still close to $r_i$ in such a way that $R_i < 2\epsilon$ and 
$$\sum_{i=1}^N\Theta(R_i) < \sigma.$$

Now, for each triple $(o_i,r_i,R_i) \in S_o \times \mathbb{R}\times \mathbb{R}$, we consider the barriers $w_i = \psi_i(\rho_i)$ from Lemma~\ref{barrier_2} and set
$$W \doteq \sum_{i=1}^N w_i \quad \text{and} \quad \Gamma \doteq \sum_{i=1}^N \gamma_i.$$
It follows from \eqref{ineq_gamma_i_2} that 
$$\Gamma \leq \sum_{i=1}^N\Theta(R_i) < \sigma.$$
By Lemma~\ref{barrier_2}, $W\in C^2(M)$, $\osc_M W \leq \sum_i \osc_M w_i < \infty$ and, for $x \in \varphi^{-1}\left(\bigcup_{i=1}^NB_{r_i}(o_i) \right)$, we can find $j \in \{1,\ldots,N\}$ with $\varphi(x) \in B_{r_j}(o_j)$ such that
\begin{equation*}
\Delta_M w_j(x) \geq \frac{(1+\cos R_j)\cos r_j}{1+\cos r_j} \geq \frac{(1+\cos(2\epsilon))\cos \epsilon}{2} = \theta_\epsilon.
\end{equation*}
Thus, for every $x \in \varphi^{-1}\left(\bigcup_{i=1}^NB_{r_i}(o_i) \right)$,
\begin{equation}
\Delta_M W(x) \geq \theta_\epsilon - \Gamma \geq \theta_\epsilon - \sigma > 0.
\end{equation}
On the other hand, for every $x \in \varphi^{-1}\left(\mathbb{S}^3\backslash\bigcup_{i=1}^NB_{r_i}(o_i) \right)$, we have
$$\Delta_M W(x) \geq -\Gamma \geq -\sigma.$$

We now take the subharmonic barrier $w_o = \psi_o(\rho_o) \in C^2(M)$ constructed in Lemma~\ref{barrier_1}, which satisfies
$$\Delta_M w_o \geq \frac{2\cos (\rho_o)}{1+\cos (\rho_o)}>0 \quad \text{in } \ M.$$
Since the equatorial limit set $\lambda_{\varphi} \subset S_o$ is compact, we can find $0<R_o<\pi/2$ with $\rho_o(x) \leq R_o$ whenever $\varphi(x) \in \mathbb{S}^3\backslash\bigcup_{i=1}^NB_{r_i}(o_i) $. Hence,
$$\Delta_M w_o(x) \geq \frac{2\cos R_o}{1+\cos R_o} = c>0 \quad \text{for } \ x \in \varphi^{-1}\left(\mathbb{S}^3\backslash\bigcup_{i=1}^NB_{r_i}(o_i) \right).$$

We then normalize and put together these barriers to build a smooth function $u \colon M \rightarrow \mathbb{R}$ given by 
$$u = \frac{1}{\theta_\epsilon - \sigma}W + \frac{\theta_\epsilon - \sigma + \Gamma}{\theta_\epsilon - \sigma}w_o,$$
which has bounded oscillation and satisfies
$$\Delta_M u \geq 1 \quad \text{on } \ M.$$

To finish the proof, let $v \doteq \sup_M u -u$ be a non-negative $C^2$-function satisfying $\Delta_M v \le-1$ in $M$. Let
$\Omega_1\Subset \Omega_2\Subset\cdots\Subset M$ be a smooth exhaustion by precompact subsets, and let $E_{\Omega_j}$ be the corresponding Dirichlet mean exit time function. A standard application of the maximum principle gives $E_{\Omega_j} \leq v$ on $\Omega_j$. Since $E_{\Omega_j}\nearrow E_M$, we conclude that, for every $x\in M$,
\[
E_M(x)\le v(x)\le\osc_M u<+\infty.
\] \qed

\appendix
\section{}\label{sec:content}
In this appendix, we present a natural extension of Theorem~\ref{thm:main} to submanifolds of $\mathbb{S}^n$. The extension was carried out with the assistance of OpenAI's ChatGPT (GPT-6) while  the authors guided the work, verified all mathematical arguments, and wrote the final text.

\vspace{2mm}
Let $\varphi \colon M^{m}\to \mathbb{S}^{n}$, $2\leq m <n$, be a complete minimal immersion of a complete $m$-dimensional Riemannian manifold $M$ contained in  $\mathbb{S}^{n}_{+}=B_{\pi/2}(o)$. We retain the notation $S_o=\partial B_{\pi/2}(o)$ and $\lambda_{\varphi}=\Lambda_{\varphi}\cap S_o$, the equatorial limit set of $\varphi$. Since $S_o$ is totally geodesic in $\mathbb{S}^{n}$ one has that $B^{\mathbb{S}^{n}}_a(q)\cap S_{o}=B_{a}^{S_o}(q)$, $q\in S_o$, $0<a<\pi$.
In order to state the main result of this appendix, we define the generalized Hausdorff measure of a compact subset $E\subset S_o$.
\begin{definition} For a compact set $E\subset S_o$, define the generalized Hausdorff measure of $E$ by \begin{equation}\mathcal{C}_{m}(E)=\lim_{\epsilon\to 0}\inf\left\{\sum_{i=1}^{N} \Theta_{m}(a_i)\colon E\subset \bigcup_{i=1}^{N} B_{a_i}^{S_o}(q_i),\, q_i\in S_o, \,0<a_i<\epsilon   \right\},\label{eq18}\end{equation} where $\Theta_{m}\colon [0, \pi] \to [0, 1]$  is given  $$\Theta_{m}(t)=\frac{\int_{0}^{t}\sin^{m-1}(s)ds}{\int_{0}^{\pi}\sin^{m-1}(s)ds}.$$
\end{definition}

\begin{remark}
Observe that $\Theta_{2}(t)=\Theta(t)$, and thus, $\mathcal{H}_2(E) = 4\pi\mathcal{C}_2(E)$, see \eqref{def_Theta}. Moreover, when $m=n-1$ we have the following relation $$C_{n-1}(E)=\mathcal{H}^{n-1}(E)/\mathcal{H}^{n-1}(S_o).$$
Since $\Theta_m(t)$ is comparable to $t^m$ near zero, it is possible to show that
\begin{equation*} \HH^m(E)=0 \quad \Rightarrow \quad \mathcal{C}_m(E)=0.
\end{equation*} 
\end{remark}

With the above notation we state the generalization of Theorem \ref{thm:main} for submanifolds of $\mathbb{S}^n$.

\begin{theorem}Let $\varphi \colon M^{m}\!\to \mathbb{S}^{n}_{\raisepunct{,}}$  be a minimal immersion of a complete Riemannian $m$-manifold contained into  an open hemisphere of $\mathbb{S}^{n}$,  $\varphi(M)\subset B_{\pi/2}(o)\subset \mathbb{S}^{n}$.
If $\mathcal{C}_{m}(\lambda_{\varphi})<1$, then $E_M<\infty.$\label{thm:main-appendix}
\end{theorem} 

In the case of hypersurfaces, Theorem \eqref{thm:main-appendix} has the following formulation.
\begin{corollary} Let $\varphi \colon M^{n-1}\to \mathbb{S}^{n}$, $n\geq 3$, be an isometric minimal immersion of a complete Riemannian $(n-1)$-manifold into an open hemisphere $\varphi(M)\subset B_{\pi/2}(o)\subset \mathbb{S}^{n}$, for some $o\in \mathbb{S}^{n}$. If $$ \mathcal{H}^{n-1}(\lambda_{\varphi})<\mathcal{H}^{n-1}(S_o),$$
then $E_M<\infty.$
\end{corollary}

Since the argument is similar to the proof of Theorem~\ref{thm:main}, we provide only a sketch.
    
\noindent{\bf Sketch of the proof of Theorem~\ref{thm:main-appendix}.}
As in Section \ref{sec:barriers}, to construct the barriers, we consider a continuous, non-increasing function $\xi \colon [0, \pi] \to \mathbb{R}$, and let $\psi\in C^{2}((0, \pi))$ be the solution of the following problem
\begin{equation}\left\{
\begin{array}{ll}
  (\psi'(t)\sin^{m-1}(t))'=\xi(t)\sin^{m-1}(t)& \!{\rm in}\,\,(0,\pi)    \\[0.2cm]  
   \lim_{t\to 0}\psi'(t)\sin^{m-1}(t)  =0&
\end{array}\right.\label{eq20}
\end{equation}
The function $\psi$ satisfies the equation $$ \psi''+ (m-1)\cot(t)\psi'(t)=\xi(t),$$and, under the initial value condition $\psi(0)=0$, it is given by
$$ \psi(t)=\int_{0}^{t}\frac{1}{\sin^{m-1}(\tau)}\int_{0}^{\tau}
\xi(s)\sin^{m-1}(s)dsd\tau.$$

We construct the first radial barrier on the open hemisphere $\mathbb{S}^{n}_{+}$ depending on the distance function $\rho_{o}(x)={\rm dist}_{\mathbb{S}^{n}}(o,x)$ from the north pole $o$, considering $\xi \equiv 1$ in \eqref{eq20} by $$\psi_{o}(t)=\int_{0}^{t}\frac{1}{\sin^{m-1}(\tau)}\int_{0}^{\tau}
\sin^{m-1}(s)dsd\tau.$$

\begin{lemma}Let $\varphi \colon M^{m}\to \mathbb{S}^{n}_{+}$ be a complete minimal $m$-submanifold and let $\omega_{o}\colon M \to \mathbb{R}$ be defined by $\omega_o(x)=\psi_{o}(\rho_{o}(\varphi(x)))$. Then, $\omega_{o}\in C^{2}(M)$ and
\begin{itemize}
\item[i.]$\Delta_{M}\omega_{o}\geq \cos(\rho_o)\geq 0 $ in $M$;
\item[ii.]  ${\rm osc}_{M}\omega_{o} =\psi_o(\pi/2)\leq \pi^{2}/8.$
\end{itemize}\label{lemma4.5}
\end{lemma}

For the second barrier, let $o_i \in S_{o}$, fix $0<r_i<R_i\leq \pi/2$, and consider the distance function $\rho_i(x)={\rm dist}_{\mathbb{S}^{n}}(o_i,x)$,  $x\in \mathbb{S}^{n}$. As in Section~\ref{sec:barriers}, we take a continuous and non-increasing function $\zeta\colon [0, \pi]\to [0,1]$ satisfying $$ \zeta_i\equiv 1 \,\,{\rm on}\,\, [0,r_i], \quad \zeta_i\equiv 0 \,\,{\rm on}\,\, [R_i,\pi]$$ Let $\psi_i$ be the solution of \eqref{eq20} for $\xi=\zeta_i-\gamma_i$, $\gamma_i\in \mathbb{R}$ with 
\begin{equation}\gamma_i=\frac{\int_{0}^{\pi}
\zeta_i(s)\sin^{m-1}(s)ds}{\int_{0}^{\pi}\sin^{m-1}(s)ds}\cdot \label{eq-gamma_i}\end{equation} With this choice of $\gamma_i$ and the fact that $\chi_{[0,r_i]}\leq \zeta_i\leq \chi_{[0,R_i]}$ we have \begin{equation}0< \Theta_{m}(r_i)\leq \gamma_i\leq \Theta_{m}(R_i)<1.\label{eq23a}\end{equation} 

\begin{lemma}Let $\varphi \colon M^{m}\to \mathbb{S}^{n}_{+}$ be a complete minimal $m$-submanifold,  and $o_i\in S_{o}=\partial \mathbb{S}^{n}_{+}$. Let $\omega_i\colon M \to \mathbb{R}$ be a function defined by $\omega_i(x)=\psi_{i}(\rho_{i}(\varphi(x))$. Then $\omega_i\in C^{2}(M)$ and 
\begin{itemize}
    \item[i.] $\Delta_{M} \omega_{i}\geq (1-\gamma_i)\cos(\rho_i)\geq (1-\Theta_{m}(R_i))\cos(r_i)$ in $\varphi^{-1}(B_{r_i}(o_i));$
    \item[ii.] $\Delta_{M} \omega_{i}\geq-\gamma_i $ in $M$;
    \item[iii.] ${\rm osc}_{M}\omega_i = \psi_{i}(\pi)<\infty$.
\end{itemize}   \label{lemma4.6}
\end{lemma}

To continue the proof of Theorem \eqref{thm:main-appendix}, we assume without loss of generality that $\lambda_{\varphi}\neq \emptyset$ and $\mathcal{C}_{m}(\lambda_\varphi)<1.$
Let $0<\epsilon < \pi/10$ and define $\theta_\epsilon=(1-\Theta_{m}(2\epsilon))\cos (\epsilon)$. Observe that $\theta_{\epsilon}\to 1$ as $\epsilon \to 0$.  By hypothesis, we have $\mathcal{C}_{m}(\lambda_{\varphi})<1$, thus we can find $\epsilon < \pi/10$ such that $$\mathcal{C}_{m}(\lambda_{\varphi})< \sigma < \theta_{\epsilon} <1.$$ The definition \eqref{eq18} provides a finite cover \[
\lambda_{\varphi}\subset \bigcup B_{r_i}^{\mathbb{S}^{n}}(o_i),\,\,\, o_i\in S_o, \,\, 0<r_i\leq \epsilon,\,\,\, \sum_{i=1}^{N}\Theta_{m}(r_i)< \sigma.\] 
By continuity and finiteness of the cover, there is $\delta \in (0, 1]$ such that \[R_i=(1+\delta)r_i\leq 2\epsilon,\,\,\,\,\, \sum_{i=1}^{N} \Theta_{m}(R_i) < \sigma.\] 

For each triple $(o_i, r_i, R_i)$ consider the barriers $\omega_i=\psi_i(\rho_i)$ from Lemma \eqref{lemma4.6} and set $$W=\sum_{i=1}^{N}\omega_i\quad {\rm and}\quad \Gamma=\sum_{i=1}^{N}\gamma_i < \sigma.$$
As in Section~\ref{sec:proof}, for every $x\in \varphi^{-1}\left(\bigcup_{i=1}^{N}B_{r_i}(o_i)\right)$, $$ \Delta_{M}W(x) \geq \theta_{\epsilon} - \Gamma \geq \theta_{\epsilon}-\sigma >0,$$
and for every $x\in \varphi^{-1}\left( \mathbb{S}^{n}\setminus \bigcup_{i=1}^{N}B_{r_i}(o_i)\right)$,  $$\Delta_{M}W(x)\geq -\Gamma > -\sigma.$$

Since the equatorial limit set $\lambda_{\varphi}\subset S_o$ is compact, we can find $R_o\in (0, \pi/2)$ such that $\rho_o(x)\leq R_o$ whenever $ \varphi(x)\in \mathbb{S}^{n}\setminus \bigcup_{i=1}^{N}B_{r_i}(o_i) $. Hence, by Lemma~\ref{lemma4.5}
$$\Delta_{M}\omega_o(x)\geq \cos(R_o)\,\,\,{\rm for}\,\,\,x\in \varphi^{-1}\left(\mathbb{S}^{n}\setminus \bigcup_{i1}^{N}B_{r_i}(o_i)\right).$$
We then normalize defining $u\colon M \to \mathbb{R}$ by $$u=\frac{1}{\theta_{\epsilon}-\sigma}W + \frac{1+\Gamma/(\theta_{\epsilon}-\sigma)}{\cos(R_o)}\omega_o.$$
Therefore, since $u$ is bounded, setting $v=\sup_{M}u - u\geq 0$, we obtain a positive smooth function $v$ satisfying $\Delta_{M}v\leq -1$.

\medskip
\noindent{\bf Acknowledgments.} The second author would like to thank
Stefano Pigola and the Department of Mathematics and Applications of
the Universit\`a degli Studi di Milano-Bicocca for the kind
hospitality during a visit in which this work was completed. Both authors were partially supported by the Conselho Nacional de Desenvolvimento Cient\'{\i}fico e Tecnol\'ogico (CNPq), Brazil: the first author under grants 303057/2018-1, 304950/2026-2  and the second author under grants 306543/2022-2, 201098/2026-1.





 \medskip

\paragraph{\bf Use of AI tools.}
A large language model was used to assist in extending the authors'
arguments to minimal submanifolds of $S^n$ of arbitrary codimension.
The resulting material was checked by the authors and is summarized
in Appendix~\ref{sec:content}. The authors take full responsibility
for its content.

\end{document}